\documentclass[11pt,reqno]{amsart}
\usepackage{amsmath,amssymb}
\usepackage[unicode,hidelinks]{hyperref}
\hypersetup{pdftitle={Quadratic Reciprocity from Discrete Walks on Paley Graphs},
 pdfauthor={Juan D. V\'elez and Carlos Cadavid},
 pdfkeywords={quadratic reciprocity, Paley graphs, Paley tournaments, walks}}
\newtheorem{theorem}{Theorem}
\newtheorem{lemma}[theorem]{Lemma}
\newcommand{\Fp}{\mathbb F_p}
\newcommand{\Q}{\mathcal Q}
\newcommand{\N}{\mathcal N}
\newcommand{\leg}[2]{\left(\frac{#1}{#2}\right)}
\title[Quadratic reciprocity from discrete walks]{Quadratic Reciprocity from Discrete Walks on Paley Graphs}
\author[J. D. V\'elez]{Juan D. V\'elez}
\address{Juan D. V\'elez, Full Professor, Departamento de Matem\'aticas,
Universidad Nacional de Colombia, Sede Medell\'in, Medell\'in, Colombia}
\author[C. Cadavid]{Carlos Cadavid}
\address{Carlos Cadavid, Universidad EAFIT, Medell\'in, Colombia}
\date{December 21, 2026}
\begin{document}
\begin{abstract}
Let $p$ and $q$ be distinct odd primes. We count walks of length $q$
on the additive group of the field with $p$ elements, allowing each
increment to be any nonzero square. Modulo $q$, cyclic rotation of the
increments reduces the count to walks with a constant increment.
A second calculation uses the square of the quadratic character matrix.
Comparing the two counts for walks from $0$ to $1$ gives quadratic
reciprocity. The argument treats Paley graphs and Paley tournaments
uniformly and requires no evaluation of a Gauss sum.
\end{abstract}
\maketitle

\section{A walk from zero to one}

Starting at $0$ in $\Fp$, take $q$ successive steps, each of which adds
a nonzero square. How many ways are there to arrive at $1$?
The answer modulo $q$ is particularly simple. A walk with constant
increment must use $q^{-1}$ at every step, and all other walks
contribute in multiples of $q$. Thus the count detects whether $q$
is a square modulo $p$.

The same count also detects whether $p$ is a square modulo $q$,
with a sign determined by the effect of reversing a step. Comparing
these two descriptions proves the following theorem.

\begin{theorem}[Quadratic reciprocity]\label{qr}
For distinct odd primes $p$ and $q$,
\[
 \leg{p}{q}\leg{q}{p}=(-1)^{(p-1)(q-1)/4}.
\]
\end{theorem}

Our starting point is the interpretation of discrete heat kernels
through walk counts, as in Cadavid et al.~\cite{CHJSV}. For the
broader connection between random walks on Cayley graphs and
quadratic reciprocity, see Terras~\cite[Chs.~6 and~8]{Terras}.
The purpose of this note is expository. We realize the Frobenius
calculation directly in the adjacency algebra and identify its
combinatorial content by rotating the increments of a walk.

\subsection*{Quadratic characters}
For an odd prime $\ell$, write $\chi_\ell(a)=\leg{a}{\ell}$,
with value $0$ at zero, $1$ on nonzero squares and $-1$ on nonsquares.
We recall briefly why
\begin{equation}\label{euler}
 a^{(\ell-1)/2}\equiv\chi_\ell(a)\pmod\ell.
\end{equation}
Multiplication by a nonzero $a$ permutes the nonzero elements of
$\mathbb F_\ell$. Taking products and cancelling gives $a^{\ell-1}=1$
in the field. Hence $a^{(\ell-1)/2}$ is $1$ or $-1$. The $(\ell-1)/2$
nonzero squares are distinct roots of $X^{(\ell-1)/2}-1$, since
each has exactly two square roots. They exhaust the roots, proving
\eqref{euler} for nonzero $a$. The case $a=0$ is immediate.
In particular, $\chi_\ell$ is multiplicative, and
$\chi_\ell(-1)=(-1)^{(\ell-1)/2}$.

\section{Rotation of the increments}

Let $\Q$ and $\N$ be the sets of nonzero squares and nonsquares
in $\Fp$, respectively. Index rows and columns by $\Fp$ and put
\[
 A(x,y)=\mathbf 1_{\Q}(y-x),\qquad
 B(x,y)=\mathbf 1_{\N}(y-x),\qquad
 C(x,y)=\chi_p(y-x).
\]
With $I$ the identity and $J$ the all-ones matrix of order $p$, we have
\begin{equation}\label{basic}
 A+B=J-I,\qquad A-B=C,\qquad 2A=J-I+C.
\end{equation}
Write $\varepsilon=\chi_p(-1)$. Reversing a step replaces its
increment $s$ by $-s$. If $\varepsilon=1$, the matrix $A$ describes
the undirected Paley graph. If $\varepsilon=-1$, exactly one of
$s$ and $-s$ is a square for each $s\ne0$, and $A$ describes the
Paley tournament.

A walk may revisit vertices. By matrix multiplication, $(A^m)(x,y)$
counts walks of length $m$ from $x$ to $y$. Each vertex has
$d=(p-1)/2$ possible next steps, so the uniform walk has transition
probabilities $(A^m)(x,y)/d^m$. We work with integer counts throughout,
since $q$ may divide $d$. All matrix congruences are entrywise.

\begin{lemma}\label{rotation}
For distinct odd primes $p,q$,
\begin{equation}\label{comb}
 2A^q\equiv J-I+\chi_p(q)C\pmod q.
\end{equation}
\end{lemma}
\begin{proof}
For fixed $x,y$, a walk is uniquely specified by a tuple
$(s_1,\ldots,s_q)\in\Q^q$ with $\sum_i s_i=y-x$ in $\Fp$.
Rotate the tuple by one position and reconstruct the walk starting
at $x$. The endpoint is unchanged because the sum is unchanged.

The rotation has order dividing $q$, so each orbit has size $1$
or $q$. Only the constant tuples survive in the count modulo $q$.
Their common increment $s$ must satisfy $qs=y-x$. Since $q$ is
invertible in $\Fp$, there is exactly one such walk if $y-x\in q\Q$,
and none otherwise. In particular there is none when $x=y$.
Consequently
\[
 (A^q)(x,y)\equiv\mathbf 1_{q\Q}(y-x)\pmod q.
\]
Multiplicativity gives $q\Q=\Q$ if $\chi_p(q)=1$ and $q\Q=\N$
otherwise. Thus $A^q$ reduces to $A$ or $B$, respectively.
Equation~\eqref{basic} gives~\eqref{comb}.
\end{proof}

\section{The character matrix and the reciprocity sign}

We now compute the same power using the signed difference $C=A-B$.
The effect of reversing an increment enters through the factor
$\varepsilon$ in the following identity.

\begin{lemma}\label{square}
Over the integers,
\[
 CJ=JC=0,\qquad C^2=\varepsilon(pI-J).
\]
\end{lemma}
\begin{proof}
Every row and column of $C$ sums to zero because $\Q$ and $\N$
have the same cardinality. For $t=y-x$, matrix multiplication gives
\[
 (C^2)(x,y)=\sum_{s\in\Fp}\chi_p(s)\chi_p(t-s).
\]
If $t=0$, each nonzero $s$ contributes $\varepsilon$, giving
$\varepsilon(p-1)$. If $t\ne0$, omit the zero term at $s=t$.
For the remaining terms,
\[
 \chi_p(s)\chi_p(t-s)
 =\varepsilon\chi_p\bigl(s(s-t)\bigr)
 =\varepsilon\chi_p\left(\frac{s}{s-t}\right),
\]
since $(s-t)^2$ is a nonzero square. The map $s\mapsto s/(s-t)$
takes $\Fp\setminus\{t\}$ bijectively onto $\Fp\setminus\{1\}$,
with inverse $u\mapsto ut/(u-1)$. The off-diagonal sum is therefore
$\varepsilon\sum_{u\ne1}\chi_p(u)=-\varepsilon$, as required.
\end{proof}

\begin{proof}[Proof of Theorem~\ref{qr}]
Lemma~\ref{square} gives $C^3=\varepsilon pC$. Multiplication
by $C^2$ and induction yield $C^{2r+1}=(\varepsilon p)^r C$ for
every $r\ge0$. Applying~\eqref{euler} at the prime $q$ gives
\[
 C^q=(\varepsilon p)^{(q-1)/2}C
 \equiv\chi_q(\varepsilon p)C\pmod q.
\]
The matrices $I,J,C$ commute. Thus the binomial theorem applies
after reduction modulo $q$, and all mixed terms in a $q$th power
vanish. Since $J^2=pJ$, we have $J^q=p^{q-1}J\equiv J\pmod q$.
Using $2^q\equiv2\pmod q$ and the oddness of $q$, we obtain
\begin{equation}\label{alg}
 2A^q\equiv(J-I+C)^q\equiv J^q-I+C^q
 \equiv J-I+\chi_q(\varepsilon p)C\pmod q.
\end{equation}

Return to the walk from $0$ to $1$. Since $C(0,1)=1$,
equations~\eqref{comb} and~\eqref{alg} give
\[
 1+\chi_p(q)\equiv 2(A^q)(0,1)\equiv1+\chi_q(\varepsilon p)\pmod q.
\]
The two character values are signs, and $1$ and $-1$ are distinct
modulo the odd prime $q$. Hence the signs agree as integers.
Finally,
\[
 \chi_p(q)=\chi_q(\varepsilon p)
 =\chi_q(p)\chi_q(-1)^{(p-1)/2}
 =\chi_q(p)(-1)^{(p-1)(q-1)/4}.
\]
Multiplying by $\chi_q(p)$ proves the theorem.
\end{proof}

\subsection*{The two calculations}
The link between rotation and Frobenius can also be seen in the
translation matrices $T_s(x,y)=\mathbf 1_{\{s\}}(y-x)$. Since
$T_sT_t=T_{s+t}$, the matrices commute, and
\[
 A^q=\left(\sum_{s\in\Q}T_s\right)^q
 \equiv\sum_{s\in\Q}T_{qs}\pmod q.
\]
Lemma~\ref{rotation} explains this identity orbit by orbit.
The second calculation expresses the same power in the
algebra spanned by $I,J,C$, where the sign of $\chi_p(-1)$
appears in the multiplication law.

\section{Three steps on a cycle and a tournament}

The distinction between a graph and a tournament is already visible
at $q=3$. In both examples, translation invariance determines the
whole matrix from its row at $0$, with columns in the order
$0,1,\ldots,p-1$.

\subsection*{The five-cycle}
For $p=5$ the increments are $\pm1$. The eight triples have sums
$3,1,-1,-3$ with multiplicities $1,3,3,1$, respectively. Thus
\[
 (A^3)(0,\cdot)=(0,3,1,1,3),\qquad A^3=3A+B.
\]
In particular $A^3\equiv B\pmod3$. Here $\varepsilon=1$ and
$\chi_5(3)=\chi_3(5)=-1$.

\subsection*{The tournament on seven vertices}
For $p=7$ the increments are $1,2,4$. The six permutations of
$(1,2,4)$ return to zero. The constant triples end at $3,6,5$,
one at each nonsquare. For triples with exactly two equal entries,
the six choices of repeated and single increments give sums
\[
 2\cdot1+2,\quad 2\cdot1+4,\quad 2\cdot2+1,\quad
 2\cdot2+4,\quad 2\cdot4+1,\quad 2\cdot4+2.
\]
Modulo $7$ these are $4,6,5,1,2,3$, each with three possible
positions for the single increment. Hence
\[
 (A^3)(0,\cdot)=(6,3,3,4,3,4,4),\qquad A^3=6I+3A+4B.
\]
Again $A^3\equiv B\pmod3$, but now $\chi_7(3)=-1$ whereas
$\chi_3(7)=1$. The factor $\varepsilon=-1$ accounts for the change
of sign. Here $d=3$, so reducing the normalized transition matrix
modulo $3$ would have required division by zero.

\end{document}